\documentclass[11pt]{amsart}

\usepackage{iftex}
\ifPDFTeX
  \usepackage[T1]{fontenc}
  \usepackage[utf8]{inputenc}
  \usepackage{lmodern}
\else
  \usepackage{fontspec}
\fi
\usepackage{microtype}
\usepackage{amssymb,mathtools}
\usepackage{geometry}
\usepackage{enumitem,needspace}
\setlist{topsep=.35em,itemsep=.2em,parsep=0pt}
\usepackage{xcolor}
\usepackage{hyperref}
\hypersetup{
  colorlinks=true,
  linkcolor=blue,
  citecolor=blue,
  urlcolor=blue,
  pdftitle={Half-Space Rigidity for Critical Semilinear Neumann Equations on Manifolds with Convex Boundary},
  pdfsubject={Semilinear elliptic equations and geometric rigidity}
}
\usepackage[nameinlink,noabbrev]{cleveref}

\allowdisplaybreaks[2]
\numberwithin{equation}{section}

\theoremstyle{plain}
\newtheorem{maintheorem}{Theorem}

\crefname{maintheorem}{theorem}{theorems}
\newtheorem{lemma}{Lemma}[section]
\newtheorem{proposition}[lemma]{Proposition}

\DeclareMathOperator{\Ric}{Ric}
\DeclareMathOperator{\divg}{div}
\DeclareMathOperator{\Vol}{Vol}
\DeclareMathOperator{\supp}{supp}

\title[Half-space rigidity for Neumann equations]{Half-Space Rigidity for Critical Semilinear Neumann Equations on Manifolds with Convex Boundary}

\author{M\'arcio Batista and Josaf\'a Joaquim}
\address{CPMAT-IM, Universidade Fe\-deral de Alagoas, Macei\'o,
AL, 57072-970, Brazil}
\email{mhbs@mat.ufal.br}
\email{josafa.junior@im.ufal.br}

\date{December 16, 2026}

\begin{document}

\begin{abstract}
We prove half-space rigidity for the critical Sobolev and Liouville
equations with homogeneous Neumann data on complete noncompact
manifolds of nonnegative Ricci curvature with smooth convex boundary.
For the critical Sobolev equation, every positive solution gives
half-space rigidity in dimensions $n\ge3$. We extend the local
sup--inf estimate of He, Sun, and Wang to intrinsic balls that meet
the convex boundary in the semilinear case. In the weak Neumann
formulation, the distance defect and the second fundamental form
contribute with favorable signs to the comparison and level-set
energy estimates.
For the surface Liouville equation, the sharp conformal area bound
follows from a logarithmic lower bound along a sequence of intrinsic
spheres. Sharp relative isoperimetry then gives half-plane rigidity
and mass $4\pi$. The coefficient in the sphere condition is optimal.
\end{abstract}

\maketitle

\section{Introduction}

In Euclidean space, positive solutions of the critical Sobolev equation
are the Aubin--Talenti bubbles. The classification without an energy
assumption is due to Caffarelli, Gidas, and Spruck
\cite{Aubin1976,Talenti1976,CaffarelliGidasSpruck1989}. On a Euclidean
half-space, even reflection gives the homogeneous Neumann classification,
with the center of the bubble on the boundary. See also Li and Zhu
\cite{LiZhu1995} for the flat boundary problem. The geometric question
addressed here is whether the existence of such a solution determines the
ambient manifold when the boundary is initially only assumed to be smooth
and weakly convex.

Throughout, $(M^n,g)$ is a smooth, complete, connected, noncompact
Riemannian manifold with smooth nonempty boundary. We assume
\begin{equation}\label{eq:geom-hyp}
\Ric_g\ge0,\qquad \mathrm{II}^{\partial M}\ge0,
\end{equation}
where $\mathrm{II}^{\partial M}(X,Y)=\langle\nabla_X\eta,Y\rangle$
and $\eta$ is the outward unit normal. The regularity of functions is understood up to the boundary.
The $C^3$ solutions in Theorems~\ref{thm:critical} and
\ref{thm:liouville} are smooth locally up to the boundary by
elliptic bootstrapping for the homogeneous Neumann problem.
For the critical equation, the nonlinearity is smooth on the
positive range of $u$. We use this regularity below for the
differentiated identities and truncation tests. We write $d_g$ for the intrinsic
distance, fix $o\in M$, and set $r(x)=d_g(o,x)$, $B_R=B_R(o)$, and
$V_g(B_R)=\Vol_g(B_R)$. Our convention is
$\Delta_g=\divg_g\nabla$, and $\mathbb R^n_+=\{x_n\ge0\}$.

Doubling a solution with homogeneous Neumann data gives a weak solution
across the seam, but the reflected metric can fail even to be $C^1$ when
the second fundamental form is nonzero, since the first normal
derivatives of the tangential metric on the two copies have opposite
signs. The doubled space may still have a synthetic lower Ricci
bound, as in the gluing theory of
Ketterer \cite{Ketterer2026}. The smooth boundaryless rigidity theorems
cannot be applied to this reflected metric directly. We work on the
original manifold and use the characterization of Honda and Sun
\cite[Theorem~4.4]{HondaSun2026} (see also Han \cite{Han2020}) to apply intrinsic Laplacian comparison
in the weak Neumann formulation.

Our first result concerns the critical Sobolev equation.

\begin{maintheorem}\label{thm:critical}
Let $n\ge3$ and suppose that $u\in C^3(M)$ is a positive solution of
\begin{equation}\label{eq:crit-neumann}
-\Delta_g u=u^{\frac{n+2}{n-2}}\quad\text{in }\operatorname{int}M,
\qquad \partial_\eta u=0\quad\text{on }\partial M.
\end{equation}
Then there is an isometry $\Phi:(M,g)\to\mathbb R^n_+$ such that
\begin{equation}\label{eq:bubble}
u\circ\Phi^{-1}(x)=\bigl(a+b|x-x_*|^2\bigr)^{-\frac{n-2}{2}},
\qquad x_*\in\partial\mathbb R^n_+,\quad a,b>0,\quad n(n-2)ab=1.
\end{equation}
\end{maintheorem}

Theorem~\ref{thm:critical} requires neither decay nor finite energy.
For $3\le n\le5$, Proposition~\ref{prop:directional} also gives a
version with curvature conditions imposed along directions of the
solution gradient.

Our second result concerns the Liouville equation on surfaces. In
dimension two, put
\[
\Theta=\lim_{R\to\infty}\frac{V_g(B_R)}{\pi R^2}.
\]
Bishop--Gromov comparison gives existence of this limit, and inclusions
between balls give independence of the center. At a boundary center,
the small-ball area ratio tends to $1/2$, so $0\le\Theta\le1/2$.

\begin{maintheorem}\label{thm:liouville}
Let $n=2$ and suppose that $u\in C^3(M)$ satisfies
\begin{equation}\label{eq:liouville-neumann}
-\Delta_g u=e^u\quad\text{in }\operatorname{int}M,
\qquad \partial_\eta u=0\quad\text{on }\partial M.
\end{equation}
Assume that one of the following holds.
\begin{enumerate}[label=\textup{(\roman*)}]
\item The conformal metric $e^u g$ satisfies
\begin{equation}\label{eq:b-area}
\int_M e^u\,dV_g\le 8\pi\Theta.
\end{equation}
\item With $m(R)=\min_{\{r=R\}}u$, one has
\begin{equation}\label{eq:b-spheres}
\limsup_{R\to\infty}\frac{m(R)}{\log R}\ge-4.
\end{equation}
\end{enumerate}
Then there is an isometry $\Phi:(M,g)\to\mathbb R^2_+$ such that
\[
u\circ\Phi^{-1}(x)=-2\log\bigl(a+b|x-x_*|^2\bigr),
\qquad x_*\in\partial\mathbb R^2_+,\quad a,b>0,\quad 8ab=1.
\]
In particular, $\int_M e^u\,dV_g=4\pi$. The coefficient $4$ in
\eqref{eq:b-spheres} is optimal. For each $\varepsilon>0$ there is a
nonflat example with totally geodesic boundary for which
$m(R)/\log R$ tends to $-(4+\varepsilon)$.
\end{maintheorem}

The area bound in \eqref{eq:b-area} is the equality threshold of the
sharp relative isoperimetric inequality applied to the superlevels of
$u$. Condition~\textup{(ii)} recovers this threshold from a sequence of
intrinsic spheres, with no restriction on how far apart they are.
In both cases the proof gives $\Theta>0$ before using isoperimetry.
An annular integral criterion is recorded after the proof as a
consequence of the $P$-function method.

\noindent\textbf{Relation to the literature.}
For the critical Sobolev equation on complete manifolds without
boundary, Fogagnolo, Malchiodi, and Mazzieri
\cite{FogagnoloMalchiodiMazzieri2023} and Catino and Monticelli
\cite{CatinoMonticelli2026} obtained rigidity under various decay or
integrability assumptions. Ciraolo, Farina, and Polvara
\cite[Theorem~1.1]{CiraoloFarinaPolvara2025} proved rigidity from
positivity alone in dimensions three through five and under polynomial
decay of order strictly greater than $(n-6)(n-2)/(4(n-4))$ in
higher dimensions. He, Sun, and Wang \cite{HeSunWang2026} proved
boundaryless rigidity for the critical $p$-Laplace equation without
decay or finite energy, answering the positive-solution part of a
problem of Sun and Wang \cite{SunWang2025}.

For Neumann problems on convex Euclidean cones, Ciraolo, Figalli, and
Roncoroni \cite{CiraoloFigalliRoncoroni2020} treated finite-energy
solutions. Chen, Dai, Gui, and Luo \cite{ChenDaiGuiLuo2026} classify
positive solutions without a finite-energy hypothesis in the isotropic
range $(n+1)/3<p<n$. On complete manifolds with smooth convex boundary,
Li \cite{Li2026} proved half-space rigidity for finite-energy Neumann
solutions with $1<p\le2$ and $p<n$. Theorem~\ref{thm:critical} obtains the
semilinear classification under the same geometric hypotheses
from positivity alone in every dimension $n\ge3$.

The analytic contribution is a scale-invariant sup--inf estimate on
intrinsic balls meeting the boundary. The comparison and contact
strategy is due to He, Sun, and Wang \cite{HeSunWang2026}. To use it
with Neumann data, we establish the weak radial comparison and
retain the boundary term in the level-set energy identity.
The comparison defect is a nonnegative measure that includes
the contribution of the boundary. Convexity makes the
boundary term in the weighted divergence identity nonnegative,
so the monotonicity of the level-set flux and its control of the
Hessian energy persist. At $p=2$ the vector source in the final
contact inequality vanishes. We also use a boundary version of
the gradient estimate of Fogagnolo, Malchiodi, and Mazzieri
\cite[Proposition~2.1]{FogagnoloMalchiodiMazzieri2023}, proved by a
weak superlevel test on intrinsic balls. Once the trace-free Hessian
vanishes, Li's geometric lemma \cite[Lemma~4.3]{Li2026} identifies
the ambient manifold.

For the Liouville equation, Chen and Li \cite{ChenLi1991} classified
finite-mass solutions on the plane. G\'alvez, Jim\'enez, and
Mira \cite{GalvezJimenezMira2012} studied the finite-area geometric
Neumann problem on the flat half-plane. Ciraolo, Farina, and Polvara
\cite{CiraoloFarinaPolvara2025}, Ou \cite{Ou2026}, and Ciraolo, Farina,
and Gatti \cite{CiraoloFarinaGatti2026} studied rigidity under
asymptotic lower bounds without boundary. Cai and Lai
\cite{CaiLai2024} used the sharp isoperimetric inequality with a
finite-mass assumption. Cai \cite[Theorem~1.2 and Proposition~1.3]{Cai2026}
removed that assumption under a logarithmic lower bound in the
boundaryless setting. The capacitary upper estimate in Cai's proof
already allows passage along a sequence of outer radii. In
Theorem~\ref{thm:liouville} we carry out the upper estimate in the weak
Neumann formulation and use relative perimeter in the sharp
isoperimetric inequality of Antonelli, Pasqualetto, Pozzetta, and
Semola \cite{APPS2024}. Its equality case gives a cone, and smoothness at
the vertex with nonempty boundary forces the half-plane. The sharpness
examples come from restricting the radial models of Cai and Lai to a
half-plane.

\textbf{The paper is organized as follows}. In Section~\ref{sec:prelim}, we establish the weak comparison formulas
and derive the $P$-function estimates. In Section~\ref{sec:proofs}, we
prove the two rigidity theorems and give the directional curvature
extension in low dimensions. In Appendix~\ref{sec:sup-appendix},
we prove the local Neumann sup--inf estimate.

\section{Preliminaries}\label{sec:prelim}

\subsection{Intrinsic comparison and the weak Neumann Laplacian}

Under \eqref{eq:geom-hyp}, the intrinsic distance and the Riemannian
volume make $M$ an $\mathrm{RCD}(0,n)$ space by
\cite[Theorem~4.4]{HondaSun2026}. Bishop--Gromov comparison gives
\begin{equation}\label{eq:BG}
V_g(B_R(x))\le\omega_n R^n\qquad x\in M,\ R>0.
\end{equation}
Here the volume density at a boundary point is at most the Euclidean
one. We write $\boldsymbol\Delta_N$ for the measure-valued Laplacian
defined weakly by
\[
\int_M\psi\,d(\boldsymbol\Delta_N h)
=-\int_M\langle\nabla h,\nabla\psi\rangle\,dV_g
\]
when the left-hand side is represented by a locally finite measure.
The test functions are compactly supported Lipschitz functions on
$M$ and may have nonzero trace on $\partial M$. For $h$ smooth up to
the boundary this means
\begin{equation}\label{eq:neumann-measure}
\boldsymbol\Delta_N h=(\Delta_g h)\,dV_g-(\partial_\eta h)\,dA_g.
\end{equation}
The weak Laplacian comparison on $\mathrm{RCD}(0,n)$
\cite[Eq.~(2.9)]{GigliViolo2023} gives, for every center $x\in M$,
\begin{equation}\label{eq:lap-comp-square}
\boldsymbol\Delta_N d_g(x,\cdot)^2\le 2n\,dV_g .
\end{equation}
This form of the comparison includes possible singular contributions
at the cut locus and at the boundary.

For any $R > 0$, we define the standard Lipschitz cutoff $\varphi = \varphi_R \in C_c^{0,1}(M)$ by
	\begin{equation}\label{eq:cutoff}
		\varphi_R(x) := \begin{cases}
			1, & r(x) \le R, \\
			2 - \dfrac{r(x)}{R}, & R < r(x) < 2R, \\
			0, & r(x) \ge 2R,
		\end{cases}
	\end{equation}
	which satisfies $0 \le \varphi_R \le 1$, $\supp(\varphi_R) \subset \overline{B_{2R}}$, and $|\nabla \varphi_R| \le \frac{1}{R}$ almost everywhere on $M$.
	
		\subsection{The \texorpdfstring{$P$}{P}-function and its boundary flux}

For either equation we use the corresponding transformation
\[
v=u^{-2/(n-2)},\quad c_n=\frac{2}{n-2}\quad(n\ge3),
\qquad
v=e^{-u/2},\quad c_2=\frac12\quad(n=2).
\]
A direct differentiation of \eqref{eq:crit-neumann} or
\eqref{eq:liouville-neumann} gives
\begin{equation}\label{eq:v-pde}
\Delta_g v=P,\qquad \partial_\eta v=0,\qquad
P=\frac1v\left(\frac n2|\nabla v|^2+c_n\right)>0.
\end{equation}
Set
\begin{equation}\label{eq:kv}
A=\nabla^2 v-\frac Pn g,\qquad k[v]=|A|^2+\Ric_g(\nabla v,\nabla v).
\end{equation}

\begin{lemma}\label{lem:P-div}
For $v$ as in \eqref{eq:v-pde},
\begin{equation}\label{eq:div-P}
\divg_g(v^{2-n}\nabla P)=n v^{1-n} k[v].
\end{equation}
For every $t\in\mathbb R$,
\begin{equation}\label{eq:div-Pt}
\begin{aligned}
\divg_g(P^{t-1}v^{2-n}\nabla P)
&\ge\left(t-\tfrac12\right)P^{t-2}v^{2-n}|\nabla P|^2 +nP^{t-1}v^{1-n}\Ric_g(\nabla v,\nabla v).
\end{aligned}
\end{equation}
On the boundary,
\begin{equation}\label{eq:dP-eta}
\partial_\eta P=-\frac n v\,\mathrm{II}^{\partial M}(\nabla v,\nabla v)\le0.
\end{equation}
\end{lemma}

\begin{proof}
Differentiating the definition of $P$ gives
\begin{equation}\label{eq:grad-P-formula}
\nabla P=\frac{n}{v}A(\nabla v,\cdot)^\sharp.
\end{equation}
By the contracted Hessian commutation identity and $\Delta_g v=P$,
$\divg_g A=(1-1/n)\,dP+\Ric_g(\nabla v,\cdot)$. Also
$\langle A,\nabla^2v\rangle=|A|^2$ since $A$ is trace-free.
When taking the divergence of $n v^{1-n}A(\nabla v,\cdot)^\sharp$,
the term from differentiating $v^{1-n}$ cancels the term containing
$dP$ in $\divg_g A$, by \eqref{eq:grad-P-formula}. This proves
\eqref{eq:div-P}. Since $|\nabla v|^2\le 2vP/n$,
\[
|\nabla P|^2\le \frac{2nP}{v}|A|^2 .
\]
The product rule in \eqref{eq:div-P}, using this inequality on the
$|A|^2$ term, proves \eqref{eq:div-Pt}. On $\partial M$, differentiating
$\langle\nabla v,\eta\rangle=0$ along the tangent vector $\nabla v$
gives $\nabla^2 v(\nabla v,\eta)=-\mathrm{II}^{\partial M}(\nabla v,\nabla v)$.
Together with \eqref{eq:grad-P-formula}, this gives \eqref{eq:dP-eta}.
\end{proof}

\subsection{A local gradient estimate up to the boundary}

\begin{proposition}\label{prop:grad-est}
Let $n\ge3$, $x\in M$ and $\rho>0$. Suppose $u$ is a positive
$C^3$ solution of \eqref{eq:crit-neumann} in $B_{2\rho}(x)$
with homogeneous Neumann data on its physical boundary. Then
\begin{equation}\label{eq:yau-bdry}
\sup_{B_\rho(x)}\frac{|\nabla u|^2}{u^2}
\le C(n)\left(\rho^{-2}+\sup_{B_{2\rho}(x)}u^{4/(n-2)}\right).
\end{equation}
\end{proposition}

\begin{proof}
Let $f=\log u$, $w=|\nabla f|^2$, and $\beta=4/(n-2)$.
The positivity of $u$ up to the boundary follows from the boundary
point lemma if positivity is assumed initially only in the interior.
The equation gives $\Delta_g f=-w-u^\beta$. By Bochner's formula,
\[
\Delta_g w+2\langle\nabla f,\nabla w\rangle
\ge\frac2n w^2-2\beta u^\beta w.
\]
On $\partial M$, the Neumann condition gives
$\partial_\eta w=-2\mathrm{II}^{\partial M}(\nabla f,\nabla f)\le0$,
by the same tangential differentiation as in \eqref{eq:dP-eta}.
Thus \eqref{eq:neumann-measure} shows that the Bochner inequality also
holds with the weak Neumann Laplacian, with all remaining terms
interpreted as densities with respect to $dV_g$.

Choose a smooth nonincreasing function $\chi:[0,\infty)\to[0,1]$
equal to one on $[0,1]$ and zero on $[3,\infty)$, with
$|\chi'|^2\le C\chi$. One may take the square of a smooth
nonincreasing cutoff. Put $\phi=\chi(d_g(x,\cdot)^2/\rho^2)$.
The chain rule for the measure-valued Laplacian and
\eqref{eq:lap-comp-square} give
\[
\boldsymbol\Delta_N\phi\ge-C\rho^{-2}\,dV_g,
\qquad
|\nabla\phi|^2\le C\rho^{-2}\phi .
\]
Indeed, the coefficient of $\boldsymbol\Delta_N d_g(x,\cdot)^2$
is $\rho^{-2}\chi'\le0$, and $|\nabla d_g(x,\cdot)^2|\le
2d_g(x,\cdot)$ where the derivatives of $\chi$ are supported.

Set $W=\phi w$, $U=\sup_{B_{2\rho}(x)}u$, and
$X=2\nabla f-2\nabla\phi/\phi$ on $\{\phi>0\}$.
The product rule gives, as measures on this set,
\[
\boldsymbol\Delta_N W+\langle X,\nabla W\rangle\,dV_g
\ge
\frac1\phi\left[\frac2nW^2-C(\rho^{-2}+U^\beta)W
-\frac C\rho W^{3/2}\right]\,dV_g.
\]
In fact, after adding the drift, the cutoff terms are
$w\boldsymbol\Delta_N\phi$ and
$\bigl(2w\langle\nabla f,\nabla\phi\rangle
-2w|\nabla\phi|^2/\phi\bigr)dV_g$. The displayed bounds on $\phi$
and $|\nabla f|=\sqrt{W/\phi}$ give the last two terms of the
inequality. Young's inequality absorbs the $W^{3/2}$ term into
$W^2/n+C\rho^{-2}W$.

Suppose $S=\max_M W$ exceeds $C(n)(\rho^{-2}+U^\beta)$, with the
constant chosen according to the preceding inequality. The right-hand
side then has density at least $c>0$ on a fixed superlevel
$\{W>k_0\}$ with $0<k_0<S$. The drift $X$ is bounded there because
$w$ is bounded on the compact support of $\phi$ and $W>k_0$ keeps
$\phi$ bounded away from zero. For $k_0<k<S$, use
$\psi=(W-k)_+$ as a compactly supported Lipschitz test on
$\{\phi>0\}$. Integration and Young's inequality give
\[
c\int_M\psi\,dV_g
\le -\int_M|\nabla\psi|^2\,dV_g
+\int_M\psi\langle X,\nabla\psi\rangle\,dV_g
\le \frac{\|X\|_\infty^2}{4}(S-k)\int_M\psi\,dV_g .
\]
The integral is positive. Taking $k$ sufficiently close to $S$ gives a
contradiction. Since $\phi=1$ on $B_\rho(x)$, this yields
\eqref{eq:yau-bdry}.
\end{proof}

\subsection{Global half-space rigidity for the Hessian equation}

\begin{proposition}\label{prop:rigidity}
Let $(M,g)$ be complete and connected with smooth nonempty boundary.
If $v\in C^3(M)$ is positive and
\begin{equation}\label{eq:hess-rigid}
\nabla^2v=2b\,g,\qquad \partial_\eta v=0
\end{equation}
for a constant $b>0$, there is an isometry
$\Phi:(M,g)\to\mathbb R^n_+$ with
$v\circ\Phi^{-1}(x)=a+b|x-x_*|^2$ for some $a>0$ and
$x_*\in\partial\mathbb R^n_+$.
\end{proposition}

\begin{proof}
We give the homothety argument of \cite[Lemma~4.3]{Li2026} in the
form needed for \eqref{eq:hess-rigid}. Set $X=\nabla v/(2b)$.
Then $\nabla_Y X=Y$ for every vector field $Y$, and $X$ is tangent
to the boundary. Along an integral curve of $X$,
$\frac{d}{dt}|X|^2=2|X|^2$. Its speed is therefore bounded on
every finite time interval. Metric completeness and tangency to
the boundary imply that its flow $F_t$ exists for all
$t\in\mathbb R$ and preserves the boundary. Since
$\mathcal L_Xg=2g$, we have $F_t^*g=e^{2t}g$ and
\[
d_g(F_t(x),F_t(y))=e^t d_g(x,y).
\]
For each $x$, the curve $F_t(x)$ has finite length on $(-\infty,0]$
and converges as $t\to-\infty$. The distance identity shows that
all such curves have the same limit $x_*$, which belongs to the
boundary by taking $x\in\partial M$. Moreover $X(x_*)=0$,
so $F_t(x_*)=x_*$.

A homothety of ratio $e^t$ rescales the norm of the second
fundamental form by the inverse ratio. Thus
\[
|\mathrm{II}|(F_t(y))=e^{-t}|\mathrm{II}|(y)
\qquad (y\in\partial M).
\]
The left side is bounded as $t\to-\infty$ by smoothness near $x_*$.
It follows that the boundary is totally geodesic. The exponential
map at $x_*$ therefore gives normal coordinates on a small inward
tangent half-ball. To see this, one may extend the metric smoothly
across the boundary in a chart and apply the inverse function
theorem to the exponential map there. Total geodesy maps the
tangent hyperplane locally onto the boundary, and the inward side
maps into $M$.

In these coordinates, $F_t$ for $t\le0$ acts by
$\xi\mapsto e^t\xi$. Indeed, $dF_t|_{x_*}=e^t\operatorname{Id}$
by $\nabla X=\operatorname{Id}$, and homotheties map geodesics to
geodesics. If $h$ is the metric in these coordinates, then
$h_{ij}(e^t\xi)=h_{ij}(\xi)$, by $F_t^*g=e^{2t}g$. Taking
$t\to-\infty$ shows $h_{ij}(\xi)=h_{ij}(0)$, so the local metric
is Euclidean. For arbitrary inward $\xi$, extend the coordinates
by the map
\[
\xi\longmapsto F_T\bigl(\exp_{x_*}(e^{-T}\xi)\bigr),
\]
where $T$ is large enough for the argument of the exponential
map to lie in the half-ball. This map is independent of $T$ and
is locally isometric, since the contraction by $e^{-T}$ and
the homothety $F_T$ have inverse ratios. It is bijective because
every point flows into the local half-ball under $F_{-T}$,
and any two preimages can be compared after a common contraction.
This gives the global isometry. In these coordinates
$\nabla^2v=2b\,g$ and $\nabla v(x_*)=0$ yield
$v=a+b|x-x_*|^2$, where $a=v(x_*)>0$.
\end{proof}

\section{Proofs of the main theorems}\label{sec:proofs}

\subsection{A Neumann sup--inf estimate}

\begin{proposition}\label{prop:sup-inf}
Suppose $n\ge3$ and let $u$ be a positive $C^3$ solution of
\eqref{eq:crit-neumann} on $B_{3R}(o)$, with homogeneous Neumann data
on the part of the boundary in that ball. Then
\begin{equation}\label{eq:sup-inf}
R^{n-2}\sup_{B_R(o)}u\,\inf_{B_{2R}(o)}u\le C(n).
\end{equation}
\end{proposition}

The proof is given in Appendix~\ref{sec:sup-appendix}. We also state
the local estimate for the transformed Laplacian that will be used
in passing from the sup--inf bound to global rigidity.

For the estimate we use the normalization of \cite{HeSunWang2026},
\begin{equation}\label{eq:hsw-normalization}
a=\frac{n-2}{2},\quad b=\frac n2,\quad
w=\sqrt a\,u^{-1/a},\quad f=\Delta_g w=\frac{1+b|\nabla w|^2}{w},
\quad E=\nabla^2w-\frac fn g,\quad K=w^{2-n}.
\end{equation}
The relation $\partial_\eta w=0$ and the scaled form of
Lemma~\ref{lem:P-div} give
\begin{align}
\operatorname{div}_N(K\nabla f)
&=n w^{1-n}\bigl(|E|^2+\Ric_g(\nabla w,\nabla w)\bigr)\,dV_g
+n w^{1-n}\mathrm{II}^{\partial M}(\nabla w,\nabla w)\,dA_g .
\label{eq:hsw-neumann}
\end{align}
Here $\boldsymbol{\operatorname{div}}_N$ is defined by pairing a
vector field against the negative gradient of a test. The boundary
density has the displayed sign since
$\partial_\eta f=-n w^{-1}\mathrm{II}^{\partial M}(\nabla w,\nabla w)$.
All tests in the following calculation are localized inside the ball
of definition of $u$.

\begin{lemma}\label{lem:local-f}
Suppose the solution of the critical Neumann equation is defined on
$B_{4R}$ and $w\ge \underline{w}>0$ there, with $R\ge4\underline{w}$. There exists
$\sigma=\sigma(n)>0$ such that, for every fixed $W'>1$,
\begin{equation}\label{eq:local-f}
\sup_{B_R\cap\{w\le W'\underline{w}\}}(f-\underline{w}^{-1})_+
\le C(n,W')\underline{w}^{-1}(\underline{w}/R)^\sigma.
\end{equation}
Moreover, for a solution on $M$ with $\underline{w}=\inf_M w>0$,
one has $f\le \underline{w}^{-1}$ on $M$.
\end{lemma}

The local estimate is proved in Appendix~\ref{sec:sup-appendix}.
For the global conclusion, fix $x$ and choose
$W'>\max\{1,w(x)/\underline{w}\}$. Keeping $W'$ fixed, apply
\eqref{eq:local-f} at $x$ and let $R\to\infty$.
The constant $C(n,W')$ multiplies the error, which tends
to zero. This gives the coefficient $1$ in $f\le \underline{w}^{-1}$.

\begin{proof}[Proof of Theorem~\ref{thm:critical}]
Let $r=d_g(o,\cdot)$. Comparison with multiples of
$r^{2-n}-T^{2-n}$ on $1<r<T$ gives
$u\ge c(1+r)^{2-n}$ on $M$. Indeed, the radial barrier is weakly
subharmonic by the comparison for $\boldsymbol\Delta_Nr$.
Choose its coefficient using the positive minimum of $u$ on
$\{r=1\}$, test by the positive part of the difference, and
let $T\to\infty$. The tests have zero trace on the artificial
spheres and are allowed to meet the physical boundary.

Combining this lower bound with \eqref{eq:sup-inf} shows that
$u$ is bounded. Using $\sup_{B_R(o)}u\ge u(o)>0$ in the same
estimate gives $\inf_{B_{2R}(o)}u\le C_uR^{2-n}$ for $R\ge1$.
In the normalization \eqref{eq:hsw-normalization}, take
$\underline{w}=\inf_M w>0$. Lemma~\ref{lem:local-f} gives $f\le \underline{w}^{-1}$.
Therefore,
$w^{1-n}|\nabla w|^2\le C w^{2-n}=C' u^2$.

Testing \eqref{eq:hsw-neumann} with the square of a cutoff
$\phi_R$ equal to one on $B_R(o)$, supported in $B_{2R}(o)$
and with $|\nabla\phi_R|\le C/R$, and using
$\nabla f=(n/w)E(\nabla w)$ and Young's inequality gives
\[
\int_{B_R(o)}w^{1-n}|E|^2\,dV_g
\le \frac C{R^2}\int_{B_{2R}(o)}w^{1-n}|\nabla w|^2\,dV_g
\le \frac {C'}{R^2}\int_{B_{2R}(o)}u^2\,dV_g .
\]
For $1<q<\min\{2,n/(n-2)\}$, the weak Harnack inequality
of Appendix~\ref{sec:sup-appendix}
and the infimum bound give
$\int_{B_{2R}(o)}u^q\,dV_g\le C_uR^{n-(n-2)q}$.
As $u$ is bounded, the final cutoff error is at most
$C_u R^{(n-2)(1-q)}$, which tends to zero.
Thus $E=0$ and $\nabla f=0$, and
Proposition~\ref{prop:rigidity} gives the half-space.
In its Euclidean coordinates $v=u^{-2/(n-2)}=a_1+b_1|x-x_*|^2$.
Substitution into $v\Delta v-\tfrac n2|\nabla v|^2=2/(n-2)$
gives $n(n-2)a_1b_1=1$.
\end{proof}

\subsection{A directional curvature condition in dimensions three through five}

The argument in this subsection uses integral moment estimates and
the signed flux in Lemma~\ref{lem:P-div}. It is independent of
Proposition~\ref{prop:sup-inf}.

Because $\partial_\eta v = 0$ on $\partial M$, integration by parts against $v^{1-q}\psi$ produces no boundary term.
	
	\begin{lemma}\label{lem:int-v}
		Let $v \in C^3(M)$, $v > 0$, satisfy \eqref{eq:v-pde}.
		\begin{enumerate}
			\item[(i)] For any $q \in \mathbb{R}$ and any $\psi \in C_c^{0,1}(M)$,
			\begin{equation}\label{eq:id-v}
				\left(\frac{n}{2} + 1 - q\right)\int_M v^{-q}|\nabla v|^2 \psi\,dV_g + c_n \int_M v^{-q}\psi\,dV_g = -\int_M v^{1-q}\langle \nabla v, \nabla\psi\rangle\,dV_g.
			\end{equation}
			\item[(ii)] For any $q, m \in \mathbb{R}$ and any $\psi \in C_c^{0,1}(M)$,
			\begin{equation}\label{eq:id-vP}
				\begin{aligned}
				\left(\frac n2+1-q\right)
				\int_Mv^{-q}P^m|\nabla v|^2\psi\,dV_g
				&+c_n\int_Mv^{-q}P^m\psi\,dV_g\\
				&=-\int_Mv^{1-q}P^m
				\langle\nabla v,\nabla\psi\rangle\,dV_g\\
				&\quad-m\int_Mv^{1-q}P^{m-1}
				\langle\nabla v,\nabla P\rangle\psi\,dV_g.
				\end{aligned}
			\end{equation}
			\item[(iii)] Assume $n>2$ and $V_g(B_R)\le C_V R^n$
for $R\ge1$. Then the following estimates hold for $R\ge1$,
with constants depending on $n,q,C_V$.
			\begin{itemize}
				\item if $2 \le q < \frac{n}{2} + 1$, then
				\begin{equation}\label{eq:est-v-grad}
					\int_{B_R} v^{-q}|\nabla v|^2\,dV_g + \int_{B_R} v^{-q}\,dV_g \le C(n,q,C_V)R^{n-q};
				\end{equation}
				\item if $0 \le q \le \frac{n}{2} + 1$, then
				\begin{equation}\label{eq:est-v}
					\int_{B_R} v^{-q}\,dV_g \le C(n,q,C_V)R^{n-q}.
				\end{equation}
			\end{itemize}
		\end{enumerate}
	\end{lemma}
	
	\begin{proof}
		Since $\partial_\eta v = 0$ on $\partial M$, the divergence theorem yields
		\[
		\int_M v^{1-q}\psi P\,dV_g = \int_M v^{1-q}\psi\Delta_g v\,dV_g = (q-1)\int_M v^{-q}|\nabla v|^2\psi\,dV_g - \int_M v^{1-q}\langle \nabla v, \nabla\psi\rangle\,dV_g.
		\]
		Substituting $vP = \frac{n}{2}|\nabla v|^2 + c_n$ gives \eqref{eq:id-v}. Replacing $\psi$ by $\psi P^m$ in \eqref{eq:id-v} immediately gives \eqref{eq:id-vP}.
		
		For (iii), the assertion for $q=0$ is the volume bound. For $q>0$, take $\psi = \varphi_R^\theta$ with $\theta > q$ in \eqref{eq:id-v}. For $2 \le q < \frac{n}{2} + 1$, applying Young's inequality twice (first with $(2, 2)$ and then with $(\frac{q}{q-2}, \frac{q}{2})$ when $q > 2$) yields
		\[
		\theta \varphi_R^{\theta-1} v^{1-q}|\nabla v||\nabla\varphi_R| \le \varepsilon \varphi_R^\theta v^{-q}|\nabla v|^2 + \varepsilon \varphi_R^\theta v^{-q} + C(\varepsilon, q, \theta)|\nabla\varphi_R|^q \varphi_R^{\theta-q}.
		\]
		Choosing $\varepsilon < \min\{\frac{n}{2} + 1 - q, c_n\}$ and using $|\nabla\varphi_R| \le R^{-1}$ supported in $B_{2R} \setminus B_R$ gives \eqref{eq:est-v-grad}. For $0 < q < 2$, \eqref{eq:est-v} follows from \eqref{eq:est-v-grad} (with some $\tilde{q} \in (2, \frac{n}{2}+1)$) and Hölder's inequality with exponents $(\frac{\tilde{q}}{q}, \frac{\tilde{q}}{\tilde{q}-q})$. Finally, for $q = \frac{n}{2} + 1$, \eqref{eq:id-v} with $\psi = \varphi_R$ gives
		\[
		\begin{aligned}
		c_n\int_{B_R}v^{-\frac n2-1}\,dV_g
		&\le\frac1R\int_{B_{2R}}v^{-\frac n2}|\nabla v|\,dV_g\\
		&\le\frac1R
		\left(\int_{B_{2R}}v^{\delta-\frac n2-1}|\nabla v|^2\,dV_g\right)^{1/2}
		\left(\int_{B_{2R}}v^{-\frac n2+1-\delta}\,dV_g\right)^{1/2}.
		\end{aligned}
		\]
		for $0 < \delta < \min\{\frac{n-2}{2},2\}$. Applying \eqref{eq:est-v-grad} to the first factor and \eqref{eq:est-v} to the second (with $2R$ in place of $R$) yields \eqref{eq:est-v} for $q = \frac{n}{2} + 1$ using the volume growth bound at $4R$.
	\end{proof}

\begin{proposition}\label{prop:directional}
For $3\le n\le5$, the conclusion of Theorem~\ref{thm:critical}
holds if \eqref{eq:geom-hyp} is replaced by $V_g(B_R)=O(R^n)$ and
\[
\Ric_g(\nabla v,\nabla v)\ge-\varepsilon_0
\left|\nabla^2v-\tfrac{\Delta_gv}{n}g\right|^2\quad\text{on }M,
\qquad
\mathrm{II}^{\partial M}(\nabla_{\partial M}v,\nabla_{\partial M}v)
\ge0\quad\text{on }\partial M,
\]
where $v=u^{-2/(n-2)}$ and $0\le\varepsilon_0<1/12$.
\end{proposition}

\begin{lemma}\label{lem:crit-base}
		Assume the curvature conditions of Proposition~\ref{prop:directional}. For any $t>(1+\varepsilon_0)/2$, $\theta \ge 2$, and $R > 0$,
		\begin{equation}\label{eq:crit-est1}
			\frac{1}{\theta^2}\left(t-\frac{1+\varepsilon_0}{2}\right)^2 \int_M \varphi_R^\theta P^{t-2} v^{2-n}|\nabla P|^2\,dV_g \le \frac{1}{R^2}\int_{B_{2R} \setminus B_R} \varphi_R^{\theta-2} v^{2-n} P^t\,dV_g.
		\end{equation}
		Furthermore, for any $q < \frac{n}{2} + 1$, $\gamma > 1$, $\theta \ge \max\{2, \gamma\}$, $t, m \in \mathbb{R}$, and $\varepsilon > 0$ sufficiently small, there exists $C > 0$ independent of $R$ such that
		\begin{align}\label{eq:crit-est2}
			\int_{B_{2R}} v^{1-q} P^{m+1}\varphi_R^\theta\,dV_g &\le \frac{C}{R^\gamma}\int_{B_{2R} \setminus B_R} \varphi_R^{\theta-\gamma} v^{1-q+\frac{\gamma}{2}} P^{m+1-\frac{\gamma}{2}}\,dV_g \nonumber \\
			&\quad +\frac{C}{R^2}\int_{B_{2R}}v^{n-2q+1}P^{2m-t+1}
			\varphi_R^{\theta-2}\,dV_g \nonumber\\
			&\quad +\varepsilon R^2\int_{B_{2R}}P^{t-2}v^{2-n}|\nabla P|^2
			\varphi_R^{\theta+2}\,dV_g.
		\end{align}
	\end{lemma}
	
	\begin{proof}
For \eqref{eq:crit-est1}, apply the product rule to
$P^{t-1}v^{2-n}\nabla P$ using \eqref{eq:div-P} and integrate
against $\varphi_R^\theta$. The boundary contribution is
nonpositive, and the curvature
condition gives $k[v]\ge(1-\varepsilon_0)|A|^2$. Using
$|\nabla P|^2\le 2nP|A|^2/v$, we obtain
\[
\left(t-\frac{1+\varepsilon_0}{2}\right)
\int_M\varphi_R^\theta P^{t-2}v^{2-n}|\nabla P|^2
\le-\theta\int_M\varphi_R^{\theta-1}P^{t-1}v^{2-n}
\langle\nabla P,\nabla\varphi_R\rangle.
\]
Cauchy--Schwarz and $|\nabla\varphi_R|\le R^{-1}$ give
\eqref{eq:crit-est1}.

For \eqref{eq:crit-est2}, set $\psi=\varphi_R^\theta$ in
\eqref{eq:id-vP}. Since $q<n/2+1$, the coefficient
$n/2+1-q$ is positive. Moreover,
\[
vP=\frac n2|\nabla v|^2+\frac{2}{n-2},
\]
so the left-hand side of \eqref{eq:id-vP} controls
$c(n,q)\int v^{1-q}P^{m+1}\varphi_R^\theta$ for some
$c(n,q)>0$.

For the cutoff term, use $|\nabla v|\le(2vP/n)^{1/2}$ and
factor
\[
\begin{aligned}
v^{1-q}P^m|\nabla v|\,\varphi_R^{\theta-1}|\nabla\varphi_R|
&\le C\bigl(v^{1-q}P^{m+1}\varphi_R^\theta\bigr)^{1-1/\gamma}\\
&\quad\times
\bigl(v^{1-q+\gamma/2}P^{m+1-\gamma/2}
\varphi_R^{\theta-\gamma}|\nabla\varphi_R|^\gamma\bigr)^{1/\gamma}.
\end{aligned}
\]
Young's inequality therefore bounds this term by an arbitrarily
small multiple of the controlled integral plus
\[
\frac{C}{R^\gamma}
\int_{B_{2R}\setminus B_R}
\varphi_R^{\theta-\gamma}
 v^{1-q+\gamma/2}P^{m+1-\gamma/2}\,dV_g.
\]
For the term containing $\nabla P$, use again
$|\nabla v|\le(2vP/n)^{1/2}$ and write its integrand as a product
of
\[
R\,P^{(t-2)/2}v^{(2-n)/2}|\nabla P|
\varphi_R^{(\theta+2)/2}
\]
and
\[
\frac{C}{R}
 v^{(n-2q+1)/2}P^{(2m-t+1)/2}
\varphi_R^{(\theta-2)/2}.
\]
Cauchy--Schwarz/Young's inequality bounds the product by
\[
\varepsilon R^2P^{t-2}v^{2-n}|\nabla P|^2\varphi_R^{\theta+2}
+\frac{C}{R^2}v^{n-2q+1}P^{2m-t+1}\varphi_R^{\theta-2}.
\]
Choosing the Young parameters sufficiently small and absorbing the
small multiples of the controlled integral proves
\eqref{eq:crit-est2}. The restrictions
$\theta\ge\max\{2,\gamma\}$ ensure that the cutoff powers are
nonnegative.
\end{proof}

\begin{proof}[Proof of Proposition~\ref{prop:directional}]
The proof of Lemma~\ref{lem:int-v} estimates moments of $v$ using
only first derivatives of the cutoffs. Under the present volume
hypothesis, each volume factor at a fixed multiple of $R$ is
bounded by $CR^n$. In particular the moment bounds have the same
powers of $R$ as under \eqref{eq:BG}. We now apply
\eqref{eq:crit-est1} with $t=1$, $t=7/10$, or $t=13/24$
according to the dimension. Each choice satisfies
$t>(1+\varepsilon_0)/2$.
\begin{itemize}
			\item \emph{Subcase $n = 3$:} Take $t = 1$ in \eqref{eq:crit-est1}. By Lemma~\ref{lem:int-v}(iii) with $q = 2 < \frac{5}{2}$ and $V_g(B_R)=O(R^n)$,
			\[
			\frac{1}{R^2}\int_{B_{2R}} v^{-1} P\,dV_g = \frac{1}{R^2}\int_{B_{2R}} v^{-2}\left(\frac{3}{2}|\nabla v|^2 + 2\right)dV_g \le C R^{-2}R^{3-2} \le \frac{C'}{R} \to 0.
			\]
			Hence $\int_M P^{-1} v^{-1}|\nabla P|^2\,dV_g = 0$, so $|\nabla P| \equiv 0$.
			
			\item \emph{Subcase $n = 4$:} Choose $t = \frac{7}{10} \in (\frac{1}{2}, 1)$ in \eqref{eq:crit-est1}, and put $\gamma = \frac{9}{5}$ for the H\"older estimate below. By Hölder's inequality with $(\frac{1}{t}, \frac{1}{1-t})$,
			\[
			\int_{B_{2R}} v^{-2} P^t\,dV_g \le \left(\int_{B_{2R}} v^{-\frac{2 - \gamma t}{1-t}}\,dV_g\right)^{1-t}\left(\int_{B_{2R}} v^{-\gamma} P\,dV_g\right)^t.
			\]
			Here $1 + \gamma = \frac{14}{5} \in [2, 3)$ and $\frac{2 - \gamma t}{1-t} = \frac{37}{15} \in (0, 3]$. Applying \eqref{eq:est-v-grad} and \eqref{eq:est-v} together with $V_g(B_R)=O(R^n)$ gives
			\[
			\frac{1}{R^2}\int_{B_{2R}} v^{-2} P^t\,dV_g \le C R^{-2} \bigl(R^{4 - \frac{2-\gamma t}{1-t}}\bigr)^{1-t} \bigl(R^{4 - (1+\gamma)}\bigr)^t = C R^{-t} \to 0.
			\]
			Hence $|\nabla P| \equiv 0$.
			
			\item \emph{Subcase $n=5$:}
Fix a cutoff exponent $m_{\rm cut}\ge4$. Since
$vP\ge\frac{2}{n-2}=\frac23$, we have
$1\le C(vP)^{\frac12+\delta_5}$ for every fixed sufficiently small
$\delta_5>0$. Fix $\delta_5=1/24$ and set $t=\frac12+\delta_5$ in
\eqref{eq:crit-est1}. Then
\[
\frac1{R^2}
\int_{B_{2R}\setminus B_R}
\varphi_R^{m_{\rm cut}-2}v^{-3}P^t\,dV_g
\le
\frac C{R^2}
\int_{B_{2R}}
\varphi_R^{m_{\rm cut}-2}
v^{-\frac52+\delta_5}P^{t+\frac12+\delta_5}\,dV_g.
\]
Apply \eqref{eq:crit-est2} with
\[
q=\frac72-\delta_5,\qquad m=2\delta_5,\qquad
\gamma=\frac32,\qquad \theta=m_{\rm cut}-2.
\]
The condition $m_{\rm cut}\ge4$ ensures
$\theta\ge\max\{2,\gamma\}$. Choosing the small parameter in
\eqref{eq:crit-est2} sufficiently small allows its gradient term
to be absorbed by the left-hand side of \eqref{eq:crit-est1}.
We obtain
\[
\begin{aligned}
\int_M\varphi_R^{m_{\rm cut}} P^{t-2}v^{-3}|\nabla P|^2\,dV_g
&\le \frac C{R^{2+\gamma}}
\int_{B_{2R}}
v^{-\frac52+\delta_5+\frac\gamma2}
P^{t+\frac12+\delta_5-\frac\gamma2}\,dV_g\\
&\quad+\frac C{R^4}
\int_{B_{2R}}v^{-1+2\delta_5}P^{t+2\delta_5}\,dV_g.
\end{aligned}
\]
For the second integral, put
$s=(\frac12+3\delta_5)^{-1}\in(1,2)$, so that
$(t+2\delta_5)s=1$. Hölder's inequality gives
\[
\begin{aligned}
\frac1{R^4}\int_{B_{2R}}v^{-1+2\delta_5}P^{t+2\delta_5}\,dV_g
&\le \frac C{R^4}
\left(\int_{B_{2R}}v^{-s+3s\delta_5}P\,dV_g\right)^{1/s}\cdot
\left(\int_{B_{2R}}v^{-\frac{s}{s-1}\delta_5}\,dV_g
\right)^{(s-1)/s}\\
&\le C R^{-4+\frac{4-s+3s\delta_5}{s}
+\frac{5(s-1)-s\delta_5}{s}}\\
&=C R^{-1/s+2\delta_5}
=C R^{-\frac12-\delta_5}\longrightarrow0,
\end{aligned}
\]
where Lemma~\ref{lem:int-v}(iii) applies for $\delta_5>0$ sufficiently
small, since $1+s-3s\delta_5\in[2,\frac72)$.

For the first integral, with $\gamma=\frac32$, the exponents reduce
to
\[
v^{-\frac74+\delta_5}P^{\frac14+2\delta_5}
=v^{-1-\delta_5}P\,(vP)^{-\frac34+2\delta_5}
\le C v^{-1-\delta_5}P
\]
provided $\delta_5<\frac38$. Since
$v^{-1-\delta_5}P=v^{-(2+\delta_5)}(vP)$, the estimates in
Lemma~\ref{lem:int-v}(iii), with $q=2+\delta_5$, imply
\[
\begin{aligned}
\frac C{R^{2+\gamma}}
\int_{B_{2R}}v^{-\frac74+\delta_5}P^{\frac14+2\delta_5}\,dV_g
&\le C R^{-\frac72}
R^{5-(2+\delta_5)}\\
&\le C R^{-\frac12-\delta_5}
=C R^{-t}\longrightarrow0.
\end{aligned}
\]
Both terms tend to zero. Therefore
\[
\int_{B_R}P^{t-2}v^{-3}|\nabla P|^2\,dV_g\longrightarrow0,
\]
and $|\nabla P|\equiv0$.
\end{itemize}
In all three cases $P$ is constant. By \eqref{eq:div-P} and
$k[v]\ge(1-\varepsilon_0)|A|^2$, the trace-free Hessian of $v$
vanishes. Proposition~\ref{prop:rigidity} and substitution in the
equation for $v$ give the conclusion of Theorem~\ref{thm:critical}.
\end{proof}

\subsection{The Liouville equation on surfaces}

\begin{proof}[Proof of Theorem~\ref{thm:liouville}]
\emph{From the sphere condition to the area bound.}
The capacity estimate in \cite[Proposition~1.3]{Cai2026} motivates
the following logarithmic test. For a fixed outer radius $R$, put
$m=m(R)$. The weak minimum principle gives $u\ge m$ in $B_R$.
Indeed, for each $\varepsilon>0$ the function $(m-\varepsilon-u)_+$
in $B_R$, extended by zero, is supported away from $\{r=R\}$
and can be used as a Neumann test in \eqref{eq:liouville-neumann}.
Let $w=u-m$ on $B_R$ and extend it by zero. This nonnegative
function is Lipschitz and compactly supported, since it vanishes on
$\{r=R\}$ and $u$ is smooth on the compact closed ball.

In dimension two, \eqref{eq:lap-comp-square}, the chain rule, and
$|\nabla r|=1$ almost everywhere give
$\boldsymbol\Delta_N\log r\le0$ away from $o$. For $0<s<R$,
let $\phi_{s,R}=[\log(R/\max\{r,s\})]_+$. Testing the equation
with $\phi_{s,R}$ gives
\[
\log(R/s)\int_{B_s}e^u\,dV_g
\le -\int_{B_R\setminus B_s}\langle\nabla w,\nabla\log r\rangle\,dV_g.
\]
To bound the last integral, test the comparison for $\log r$ by
$w$ times a radial function rising linearly from zero to one
on $[s,s+h]$. Letting $h\downarrow0$ and using coarea and
Lebesgue differentiation gives, for almost every $s<R$,
\begin{equation}\label{eq:b-capacity}
\log(R/s)\int_{B_s}e^u\,dV_g
\le \frac{1}{s}\int_{\{r=s\}}(u-m(R))\,d\mathcal H^1.
\end{equation}
The zero trace of $w$ on the outer sphere permits this argument
without any regularity assumption on that sphere.

Choose $R_j\to\infty$ such that $m(R_j)\ge-(4+o(1))\log R_j$.
We can use \eqref{eq:b-capacity} for almost every fixed $s$ and
all $j$ with $R_j>s$, since the exceptional sets are countable
in number. Letting $j\to\infty$ gives
$\int_{B_s}e^u\,dV_g\le 4\mathcal H^1(\{r=s\})/s$. Multiply by
$s$ and integrate from $T$ to $2T$. Since the left-hand mass is
nondecreasing and coarea gives
$\int_T^{2T}\mathcal H^1(\{r=s\})\,ds=V_g(B_{2T})-V_g(B_T)$,
we get
\[
\int_{B_T}e^u\,dV_g
\le\frac{4[V_g(B_{2T})-V_g(B_T)]}{\int_T^{2T}s\,ds}.
\]
Letting $T\to\infty$ yields \eqref{eq:b-area}.

\medskip
\noindent\emph{Relative isoperimetry and equality.}
Write $\mathcal M=\int_M e^u\,dV_g$. Under \eqref{eq:b-area},
$0<\mathcal M<\infty$ and $\Theta>0$. For $E_t=\{u>t\}$,
write $F(t)=\int_{E_t}e^u\,dV_g$. Each $E_t$ has finite area.
We justify the flux identity even when $E_t$ is unbounded.
Let $h_{\varepsilon_{\rm lev}}$ be zero on $(-\infty,t]$, rise linearly to one
on $[t,t+\varepsilon_{\rm lev}]$, and be one thereafter. Set
$H_{\varepsilon_{\rm lev}}(s)=\int_{-\infty}^s h_{\varepsilon_{\rm lev}}(\tau)\,d\tau$, so that
$0\le H_{\varepsilon_{\rm lev}}(u)\le(u-t)_+\le e^{u-t}$. Use a cutoff
$\chi_R$ with $0\le\chi_R\le1$, equal to one on $B_R$,
supported in $B_{2R}$, and satisfying
$\boldsymbol\Delta_N\chi_R=(\Delta_N\chi_R)\,dV_g$ with
$\|\Delta_N\chi_R\|_\infty\le CR^{-2}$. In particular the measure
has no singular part at the physical boundary. Apply \cite[Lemma~A.2]{GigliTamanini2021} at radius one to
$(M,R^{-1}d_g,dV_g)$. The lemma gives a function in
$\mathrm{Test}^{\infty}$, supported in the ball of radius two
for the rescaled distance, with bounded Laplacian.
On returning to $d_g$, the Laplacian is multiplied by $R^{-2}$.
Testing the equation with $\chi_R h_{\varepsilon_{\rm lev}}(u)$ yields
\[
\int_M \chi_R e^u h_{\varepsilon_{\rm lev}}(u)\,dV_g
=\int_M\chi_R h_{\varepsilon_{\rm lev}}'(u)|\nabla u|^2\,dV_g
-\int_M H_{\varepsilon_{\rm lev}}(u)\Delta_N\chi_R\,dV_g .
\]
The last term tends to zero. Fatou's lemma first gives integrability
of $h_{\varepsilon_{\rm lev}}'(u)|\nabla u|^2$, and dominated convergence then allows
$R\to\infty$. Coarea and differentiation in $t$ as $\varepsilon_{\rm lev}\downarrow0$
give
\[
F(t)=\int_{\{u=t\}\cap\operatorname{int}M}
|\nabla u|\,d\mathcal H^1
\quad\text{for almost every }t .
\]
The critical set of $u$ has area zero. Indeed, the Hessian vanishes
almost everywhere on $\{\nabla u=0\}$ by locality of weak
derivatives, whereas $\Delta_gu=-e^u<0$. Coarea therefore gives
absolute continuity of $F$ and
\[
-F'(t)=e^t\int_{\{u=t\}\cap\operatorname{int}M}
|\nabla u|^{-1}\,d\mathcal H^1
\quad\text{for almost every }t .
\]
For almost every $t$, the relative perimeter of $E_t$ is the length
of this level in the interior. In particular it is finite by the two
flux formulas and Cauchy--Schwarz. The sharp relative isoperimetric
inequality \cite[Theorem~1.1]{APPS2024} now gives
\[
-F(t)F'(t)\ge e^t\operatorname{Per}_M(E_t)^2
\ge 4\pi\Theta e^t V_g(E_t).
\]
Integrating and using
$\int_{\mathbb R}e^t V_g(E_t)\,dt=\mathcal M$ gives
$\mathcal M^2/2\ge 4\pi\Theta\mathcal M$. In view of
\eqref{eq:b-area}, equality holds, and almost every superlevel
of positive area realizes equality in the relative isoperimetric
inequality. For the equality statement in \cite[Theorem~1.1]{APPS2024},
the required set has finite perimeter and measure in $(0,\infty)$.
Here $E_t$ satisfies these conditions for almost every $t$ with
$V_g(E_t)>0$ by the flux bounds and finiteness of $\mathcal M$.
By that result, $M$ is a
two-dimensional metric cone. That cone is isometric to its own
metric tangent cone at the vertex. Smoothness of $M$ identifies
the tangent cone as the plane at an interior point and the closed
half-plane at a boundary point. The plane is excluded by the
nonempty boundary. Thus $\Theta=1/2$ and $\mathcal M=4\pi$.
Even reflection of $u$ across the flat boundary gives an entire
finite-mass solution, with twice the mass. The classification of
Chen and Li \cite{ChenLi1991} gives the bubble, and the
reflection symmetry places its center on the boundary.
Substitution gives $8ab=1$.

\medskip
\noindent\emph{Optimality.}
Restrict the radial examples of Cai and Lai \cite{CaiLai2024} to
the closed upper half-plane. In our normalization, writing
$\rho=|x|$ and taking $1/2<\gamma<1$, the metric and solution are
\[
g_\gamma=\gamma(1+\rho^2)^{-2(1-\gamma)}g_{\mathrm{eucl}},
\qquad
u_\gamma=\log 8-2\gamma\log(1+\rho^2).
\]
The conformal formula for the Laplacian gives
$-\Delta_{g_\gamma}u_\gamma=e^{u_\gamma}$, and
$K_{g_\gamma}=4(1-\gamma)\gamma^{-1}(1+\rho^2)^{-2\gamma}>0$.
Reflection across the horizontal axis makes the boundary totally
geodesic and gives the Neumann condition. The intrinsic distance
from the origin is the radial length
$\sqrt{\gamma}\int_0^\rho(1+s^2)^{-(1-\gamma)}\,ds$,
as follows by comparing every path with its radial projection.
It grows as a positive constant times $\rho^{2\gamma-1}$, so the
metric is complete and $m(R)/\log R$ tends to
$-4\gamma/(2\gamma-1)$. As $\gamma$ runs from $1/2$ to $1$,
this coefficient runs from $-\infty$ to $-4$.
\end{proof}

We use the following elementary cutoff construction, in the spirit
of capacity criteria for parabolicity \cite{Grigoryan1999}.

\begin{lemma}\label{lem:distributed}
Let $R_j=2^jR_0$ and let $W>0$ be locally integrable. Suppose
$b_j\ge R_j^{-2}\int_{B_{R_{j+1}}\setminus B_{R_j}}W\,dV_g$ are
positive and $\sum_j b_j^{-1}=\infty$. For each fixed $J$ there are
compactly supported Lipschitz cutoffs equal to one on $B_{R_J}$ with
$\int_M W|\nabla\chi|^2\,dV_g$ arbitrarily small.
\end{lemma}

\begin{proof}
Fix $J$ and let $N\ge J$. We construct a radial cutoff $\chi_N$
that equals one on $B_{R_J}$ and vanishes outside $B_{R_{N+1}}$.
On each annulus $B_{R_{j+1}}\setminus B_{R_j}$, with $J\le j\le N$,
let $\chi_N$ decrease linearly as a function of the distance $r$
by an amount $d_j\ge0$. We require $\sum_{j=J}^N d_j=1$ so that
the cutoff reaches zero at $R_{N+1}$.

Since $R_{j+1}-R_j=R_j$ and $|\nabla r|\le1$ almost everywhere,
we have $|\nabla\chi_N|\le d_j/R_j$ on the $j$th annulus.
By the definition of $b_j$, it follows that
\[
\int_M W|\nabla\chi_N|^2\,dV_g
\le \sum_{j=J}^N \frac{d_j^2}{R_j^2}
   \int_{B_{R_{j+1}}\setminus B_{R_j}} W\,dV_g
\le \sum_{j=J}^N b_jd_j^2.
\]
Choose
\[
d_j=\frac{b_j^{-1}}{\sum_{k=J}^N b_k^{-1}}.
\]
These numbers sum to one, and the energy is bounded by
\[
\sum_{j=J}^N b_jd_j^2
=\left(\sum_{j=J}^N b_j^{-1}\right)^{-1}.
\]
Since $\sum_j b_j^{-1}=\infty$, this bound tends to zero as
$N\to\infty$ with $J$ fixed.
\end{proof}

\begin{proposition}\label{prop:b-annular}
The conclusion of Theorem~\ref{thm:liouville} also holds if, for some
$R_0>0$ and $R_j=2^jR_0$,
\[
\sum_{j=0}^\infty
\left(\frac{1}{R_j^4}\int_{B_{R_{j+1}}\setminus B_{R_j}}
e^{-u/2}\,dV_g\right)^{-1}=\infty .
\]
\end{proposition}

\begin{proof}
Set $v=e^{-u/2}$ and $P=(|\nabla v|^2+1/2)/v$. In dimension two
the trace-free tensor $A$ has opposite eigenvalues, so
$|A(X,\cdot)|^2=|A|^2|X|^2/2$. The divergence identity and the
boundary formula in Lemma~\ref{lem:P-div} give
$\Delta_g\log P\ge0$ and $\partial_\eta\log P\le0$.
It follows by convex increasing composition that
$U=\log(1+P)$ has the same two signs. Testing with $\chi^2 U$ yields
$\int_M\chi^2|\nabla U|^2\le4\int_M U^2|\nabla\chi|^2$.
Also $U^2\le CP$.

The cutoff estimate of
\cite[Section~6, Eq.~(6.5)]{CiraoloFarinaPolvara2025} carries over
because $\partial_\eta v=0$. In fact, testing $\Delta_gv=P$
with $\varphi_R^2$ and using $|\nabla v|^2\le vP$ gives
\[
\int_{B_R}P\,dV_g\le\frac{4}{R^2}
\int_{B_{2R}\setminus B_R}v\,dV_g.
\]
Thus the cost $R_j^{-2}\int_{B_{R_{j+1}}\setminus B_{R_j}} U^2\,dV_g$
is bounded by a fixed multiple of the normalized $v$-moment on the
next annulus. The assumed divergence and Lemma~\ref{lem:distributed}
give $\nabla U=0$. Then $P$ is constant, and
Lemma~\ref{lem:P-div} and Proposition~\ref{prop:rigidity} give the
half-plane and the stated bubble.
\end{proof}

Nonnegative Gauss curvature only outside a compact set does not
suffice for Theorem~\ref{thm:liouville}. To see this, take the
Euclidean bubble $u_0=\log 8-2\log(1+|x|^2)$ on the half-plane
and perturb it to $u_\epsilon=u_0+\epsilon h$, where $h$ is a
smooth radial function of compact support, equal to a nonzero
constant near the origin. For small $\epsilon\ne0$ the metric
$g_\epsilon=(-\Delta_{\mathrm{eucl}}u_\epsilon)e^{-u_\epsilon}
g_{\mathrm{eucl}}$ is positive and Euclidean outside a compact
set. It satisfies $-\Delta_{g_\epsilon}u_\epsilon=e^{u_\epsilon}$
and has totally geodesic boundary with homogeneous Neumann data
by reflection. Since the logarithm of the conformal factor is
nonzero and compactly supported, the metric is nonflat. Its
asymptotic area ratio is $1/2$, and its conformal area is $4\pi$
by integration of $-\Delta_{\mathrm{eucl}}u_\epsilon$. The sphere
condition also holds, since the metric is Euclidean and
$u_\epsilon=u_0$ outside a compact set.

\appendix
\section{Proof of the Neumann sup--inf estimate}\label{sec:sup-appendix}

We specialize the strategy of He, Sun, and Wang
\cite[arXiv:2612.13249v1, Sections~3--6]{HeSunWang2026} to $p=2$.
We give the proof in the weak Neumann formulation. Throughout the
appendix $n\ge3$, $p_c=(n+2)/(n-2)$, and $w,f,E,K,a,b$ have the
normalization in \eqref{eq:hsw-normalization}. We suppress $dV_g$
in volume integrals.

A test supported on an intrinsic ball is taken relative to $M$.
The energy is $\int|\nabla\phi|^2\,dV_g$, with no restriction on the
trace at the physical boundary. It agrees with the local Cheeger
energy, using the intrinsic distance and the smooth metric up to
the boundary. Relative Bishop--Gromov comparison supplies the lower
volume-ratio bound with exponent $n$. Together with the weak
$(1,1)$-Poincar\'e inequality on $\mathrm{RCD}(0,n)$
\cite{Rajala2012}, this gives the normalized local Sobolev
inequality of exponent $2^*=2n/(n-2)$ and the quadratic Poincar\'e
inequality \cite[Theorem~5.1 and Section~10.1]{HajlaszKoskela2000}.
The same first-order framework applies to a measurable coefficient
$H$ with $\lambda g\le H\le\Lambda g$ by equivalence of the energies.
For the homogeneous theory on metric and local Dirichlet spaces,
see \cite{KinnunenShanmugalingam2001,Sturm1996}.

We make explicit the two iteration estimates used below.
If $Y\ge0$ satisfies
$\int|\nabla(\phi Y^{m/2})|^2\le C_0\int Y^m|\nabla\phi|^2$
for $m\ge m_0$, choose concentric radii
$\rho_j=\rho_\infty+2^{-j}(\rho_0-\rho_\infty)$ of fixed ratio,
and let $m_j=m_0(n/(n-2))^j$. The normalized Sobolev inequality,
with cutoffs at scale $\rho_j-\rho_{j+1}$, gives
\[
 \|Y\|_{L^{m_{j+1}},\mathrm{avg}(B_{\rho_{j+1}})}
 \le [C(1+C_0)4^j]^{1/m_j}
       \|Y\|_{L^{m_j},\mathrm{avg}(B_{\rho_j})}.
\]
The volume ratios in this step are bounded by relative
Bishop--Gromov comparison. Since
$\sum_j m_j^{-1}=n/(2m_0)$ and $\sum_j j/m_j<\infty$,
the supremum estimate has a constant bounded by
$C(1+C_0)^{n/(2m_0)}$. This proves the polynomial dependence
used in the proof of Lemma~\ref{lem:local-f}.

If $Y\ge0$ and $\operatorname{div}_N(H\nabla Y)\le F\,dV_g$
weakly on $B_{4\rho}$, with $F\in L^s$ and $s>n/2$, then
\begin{equation}\label{eq:app-weak-harnack}
 \left(\frac{1}{V_g(B_{2\rho})}\int_{B_{2\rho}}Y^\nu\right)^{1/\nu}
 \le C\left(\inf_{B_\rho}Y+
            \rho^2\left(\frac{1}{V_g(B_{4\rho})}
            \int_{B_{4\rho}}|F|^s\right)^{1/s}\right)
\end{equation}
for some $\nu>0$ and $C$ depending only on $n,s,\lambda,\Lambda$.
Here is the source-term argument. Put
$Z=Y+\rho^2\|F\|_{L^s,\mathrm{avg}(B_{4\rho})}+\epsilon$
and $g_0=|F|/(Z-Y)$, with $\epsilon>0$. Then
$\operatorname{div}_N(H\nabla Z)\le g_0 Z\,dV_g$ and
$\|g_0\|_{L^s,\mathrm{avg}(B_{4\rho})}\le\rho^{-2}$.
For $t>0$, test with $\phi^2 Z^{-t-1}$ to obtain
\[
 \int|\nabla(\phi Z^{-t/2})|^2
 \le C(1+t)^2\left(\int Z^{-t}|\nabla\phi|^2+
                         \int g_0(\phi Z^{-t/2})^2\right).
\]
The estimate follows by Young's inequality from the term
$(t+1)\phi^2 Z^{-t-2}\langle H\nabla Z,\nabla Z\rangle$.
For a function $U$ supported in a ball concentric with
$B_{4\rho}$ and of radius between $\rho$ and $3\rho$,
use H\"older and interpolate its normalized $L^{2s/(s-1)}$
norm between $L^2$ and $L^{2^*}$ with parameter $n/(2s)<1$.
The normalized Sobolev inequality and Young's inequality
absorb the $g_0$ term into the gradient term, at the cost
of a factor polynomial in $1+t$ multiplying
$\rho^{-2}\int U^2$. Applied to $U=\phi Z^{-t/2}$ and
iterated with $t_j=\nu(n/(n-2))^j$, this gives
\[
 (\inf_{B_\rho}Z)^{-1}
 \le C\left(\frac{1}{V_g(B_{2\rho})}
                         \int_{B_{2\rho}}Z^{-\nu}\right)^{1/\nu}.
\]
To pair the two signs of the power, test with $\phi^2/Z$.
On balls of radius $r$ with the dilated cutoff support in
$B_{4\rho}$ this gives
$V_g(B_r)^{-1}\int_{B_r}|\nabla\log Z|^2\le C r^{-2}$:
indeed, volume comparison bounds the local mean of $g_0$ by
$C\rho^{-2}(\rho/r)^{n/s}\le Cr^{-2}$.
Poincar\'e and the local John--Nirenberg inequality on the
doubling space give
$(V_g(B_{2\rho})^{-1}\int_{B_{2\rho}}Z^\nu)(V_g(B_{2\rho})^{-1}\int_{B_{2\rho}}Z^{-\nu})\le C$
for sufficiently small $\nu>0$. The local version uses a
fixed surrounding dilation inside $B_{4\rho}$, by working
with balls of a fixed small fraction of $\rho$ and comparing
their means on overlaps. Combining the two estimates and
letting $\epsilon\downarrow0$ proves
\eqref{eq:app-weak-harnack}. All the tests may have nonzero
trace on the physical boundary.

For a positive supersolution of $-\Delta_N Y\ge0$ we also
use the $L^\nu$ mean on $B_\rho$ bounded by the infimum on
$B_{2\rho}$, with the equation on $B_{8\rho}$, for every
$\nu<n/(n-2)$. Starting from the small exponent given by
\eqref{eq:app-weak-harnack} at scale $2\rho$, the test
$\phi^2Y^{s-1}$, $0<s<1$, raises an available mean exponent
$s$ to $ns/(n-2)$ on a smaller ball. Finite iteration
from $B_{4\rho}$ to $B_\rho$ gives each exponent in the
strict range. All constants remain uniform in the centers.

We will use the local bound
\begin{equation}\label{eq:app-grad-int}
 \int_{B_\rho}|\nabla u|\le C\rho^{-n/2}V_g(B_{2\rho})
\end{equation}
if the equation holds on $B_{2\rho}$. To see this, fix
$0<\tau_0<\min\{1,(p_c-1)/2\}$ and test with $\phi^\beta u^{-\tau_0}$,
with $\beta\ge 2(p_c-\tau_0)/(p_c-1)$ and $\phi$ a standard cutoff.
Young's inequality gives
\[
 \int\phi^\beta u^{p_c-\tau_0}
 +\int\phi^\beta u^{-1-\tau_0}|\nabla u|^2
 \le C\int\phi^{\beta-2}u^{1-\tau_0}|\nabla\phi|^2 .
\]
H\"older's inequality bounds the first factor on the right by
$(\int\phi^\beta u^{p_c-\tau_0})^{(1-\tau_0)/(p_c-\tau_0)}$,
with the remaining power of the cutoff nonnegative.
The two terms on the left are thus at most
$C V_g(B_{2\rho})\rho^{-a(p_c-\tau_0)}$.
Use H\"older on $u^{1+\tau_0}$, since $1+\tau_0<p_c-\tau_0$,
and Cauchy--Schwarz with the weighted gradient bound. This gives
\eqref{eq:app-grad-int} because $a(p_c+1)/2=n/2$, where $a$ was defined in \eqref{eq:hsw-normalization}.

\begin{proof}[Proof of Lemma~\ref{lem:local-f}]
On $B_{2R}$ the gradient estimate of
Proposition~\ref{prop:grad-est} on balls of scale $\underline{w}$ yields
$|\nabla w|\le Cw/\underline{w}$, since $w\ge \underline{w}$ on $B_{4R}$ and $R\ge4\underline{w}$.
Thus $\underline{w}f\le Cw/\underline{w}$. Set $\tau=a/(n-1)$, and, for $0<\delta<1/4$,
let $\Psi(1)=1$ and
\[
 \Psi'(s)=s^{a-1}\left(\frac{s}{s-1+\delta}\right)^{2b},
 \qquad
 G=(\underline{w}f)^\tau-(1+\delta)^\tau-\delta^{2b+1}\Psi(w/\underline{w}).
\]
Writing $s=w/\underline{w}$, we have $c s^a\le\Psi(s)\le C\delta^{-2b}s^a$.
The trace-free inequality
$|E(X)|^2\le (n-1)|E|^2|X|^2/n$ and \eqref{eq:hsw-neumann}
give, away from $|\nabla w|=0$,
\[
 \operatorname{div}_N(K\nabla f)
 \ge \frac{w}{(n-1)|\nabla w|^2}K|\nabla f|^2\,dV_g.
\]
The coefficient in the product rule for $f^\tau$, after
division by $\tau f^{\tau-2}$, is
$wf/((n-1)|\nabla w|^2)+\tau-1=b/((n-1)(wf-1))>0$.
On $\{G\ge0\}$ the identity $wf=1+b|\nabla w|^2$ gives
$b|\nabla w|^2\ge w/\underline{w}-1+\delta$. Hence
\[
 \operatorname{div}_g(K\nabla\Psi(w/\underline{w}))
 =\frac{w^{1-n}}{\underline{w}}\Psi'(w/\underline{w})
 \left(1-\frac{2b(1-\delta)|\nabla w|^2}{w/\underline{w}-1+\delta}\right)
 \le-\frac{w^{1-n}}{2\underline{w}}\Psi'(w/\underline{w}).
\]
The flux of $\Psi(w/\underline{w})$ vanishes, while that of $(\underline{w}f)^\tau$ is
nonpositive. On the active set,
$\delta^{2b+1}s^a\le C s^\tau$ and $a>\tau$ imply
$s\le C\delta^{-C}$. Thus for a dimensional $N>0$,
increased if necessary,
\[
 c\underline{w}^{2-n}\delta^N\le K\le C \underline{w}^{2-n}\delta^{-N},\qquad
 \operatorname{div}_N(K\nabla G)\ge c \underline{w}^{-n}\delta^N G_+\,dV_g,
 \qquad G_+\le C\delta^{-N}.
\]
The inequalities are tested where $G>0$; the supports of the
truncated tests avoid $\{\nabla w=0\}$. Testing by
$\phi^2G_+^{m-1}$ gives
\begin{align*}
 \int|\nabla(\phi G_+^{m/2})|^2
 &\le C\delta^{-2N}\int G_+^m|\nabla\phi|^2,\\
 \int\phi^2 G_+^2
 &\le C \underline{w}^2\delta^{-2N}\int G_+^2|\nabla\phi|^2\qquad(m=2).
\end{align*}
Use a cutoff on $B_{2R}$ equal to one on $B_{3R/2}$ in the
second line, and iterate the first line from $B_{3R/2}$ to
$B_R$. After increasing the dimensional exponent,
$\sup_{B_R}G_+\le C(\underline{w}/R)\delta^{-N}$.
Taking $\delta=(\underline{w}/R)^{1/(N+1)}$ when this is less than $1/4$,
we get $G_+\le C\delta$. On $w\le W'\underline{w}$ the term
$\delta^{2b+1}\Psi(w/\underline{w})$ is at most $C_{W'}\delta$.
This proves \eqref{eq:local-f}. For the remaining bounded range
of $R/\underline{w}$, the preliminary bound $\underline{w}f\le Cw/\underline{w}$ suffices.
\end{proof}

We also record the estimate on a ball with $\underline{w}\le w\le W$,
where $R\ge4\underline{w}$. For $0<\kappa<\min\{a,1,\sigma/2\}$, it is
\begin{equation}\label{eq:app-higher-f}
 \sup_{B_{R/4}}(f-\underline{w}^{-1})_+
 \le C\left(WR^{-2}+\underline{w}^{\sigma-\kappa-1}R^{-\sigma}W^\kappa\right).
\end{equation}
If $4\underline{w}\le R<16\underline{w}$, the preliminary gradient estimate from
the proof of Lemma~\ref{lem:local-f} gives $\underline{w}f\le Cw/\underline{w}$ on
$B_{R/4}$. Thus $(f-\underline{w}^{-1})_+\le CW/\underline{w}^2\le C'WR^{-2}$,
which proves \eqref{eq:app-higher-f} in this range.
For $R\ge16\underline{w}$, set $Z=w^{-\kappa}(f-\underline{w}^{-1})$,
$H=w^{2\kappa}K$, and $Y=(Z-Z_0)_+$,
where $Z_0=C \underline{w}^{\sigma-\kappa-1}R^{-\sigma}$. By
\eqref{eq:local-f}, applied at radius $R$ with the equation
on $B_{4R}$ and with a fixed large $W'$ depending on $n,\kappa$,
the active set is contained in $\{w>W'\underline{w},\ f>\underline{w}^{-1}\}$.
On this set the identity
$H\nabla Z=w^\kappa K\nabla f-(f-\underline{w}^{-1})K\nabla w^\kappa$
has nonpositive physical flux. The mixed gradient terms cancel, and
\[
 \operatorname{div}_g(K\nabla w^\kappa)
   =\kappa w^{\kappa-n}
      [wf-(n-1-\kappa)|\nabla w|^2]
   \le -c w^{\kappa-n}wf
\]
on the active set, upon increasing the fixed threshold $W'$.
It follows that $\operatorname{div}_N(H\nabla Z)
\ge c HZ|\nabla\log w|^2\,dV_g$ there.
Test with $\phi^2Y^{m-1}/H$. Since
$|\nabla\log H|=|2\kappa+2-n||\nabla\log w|$,
Young's inequality, for $m\ge m_0(n,\kappa)$, gives
\[
 cm\int\phi^2Y^{m-2}|\nabla Y|^2+
 c\int\phi^2Y^m|\nabla\log w|^2
 \le \frac C m\int Y^m|\nabla\phi|^2.
\]
On this set $|\nabla\log w|^2\ge cW^{\kappa-1}Y$ by the
formula for $wf$. Choose $\phi$ as a cutoff to the power
$1+m_0$ and take $m=m_0$. H\"older gives a normalized
$L^{m_0+1}$ bound $C W^{1-\kappa}R^{-2}$ on $B_{R/2}$.
Iterating the gradient inequality gives the same supremum bound
on $B_{R/4}$. Multiplying $Y+Z_0$ by $W^\kappa$ proves
\eqref{eq:app-higher-f}.

\subsection{Radial comparison at a selected point}

We describe the estimates in a form suitable for a sequence where
the left-hand side of \eqref{eq:sup-inf} tends to infinity.
Fix a center $x$ and write $r=d_g(x,\cdot)$. Suppose that on
$B_{2T}(x)$ we have $f\le1/h$. Put
\[
 L=(2nh)^{-1/2},\quad \ell=\sqrt h/L,\quad
 d=\frac{\sqrt{w(x)-h}}{L},\quad
 U(r)=\left(\frac{\sqrt a}{h+L^2r^2}\right)^a,\quad
 \theta=\frac{V_g(B_\ell(x))}{\ell^n}.
\]
Thus $\ell=\sqrt{2n}\,h$. We will use this comparison when
$d/\ell\to0$ and $\ell/T\to0$, with the equation on $B_{8T}(x)$.
The bound on $f$ gives $w\ge h$, $|\nabla\sqrt{w-h}|\le L$
in the regularized sense, and
\begin{equation}\label{eq:app-radial-lower}
 U(r+d)\le u\le U(0),\qquad |\nabla\sqrt w|\le L .
\end{equation}
The first inequality follows by integrating the gradient bound for
$\sqrt{w-h+\epsilon}$ along a minimizing segment from $x$ and
then taking $\epsilon\downarrow0$.

The measure $D_x=(n-1)r^{-1}dV_g-\boldsymbol\Delta_N r$ is
nonnegative by \eqref{eq:lap-comp-square} and the chain rule.
The radial equation and its weak counterpart give
$-\boldsymbol\Delta_N U=U^{p_c}\,dV_g-|U'|D_x$.
The identity extends across $x$ by a radial cutoff, since
$|U'|=O(r)$ and $V_g(B_\epsilon(x))=O(\epsilon^n)$.
For a cutoff $\phi$ equal to one on $B_T(x)$ and supported in
$B_{2T}(x)$, test the equation for $u$ by $\phi^2U^2/u$ and
the radial equation by $\phi^2U$. Subtraction gives
\begin{align}
 &\int\phi^2\left[|\nabla U-U\nabla\log u|^2+
                         U^2(u^{p_c-1}-U^{p_c-1})\right]
    +\int\phi^2U|U'|\,dD_x \notag\\
 &\qquad=2\int\phi\left(U^2\nabla\log u-U\nabla U\right)
                              \cdot\nabla\phi .\label{eq:app-picone}
\end{align}
For $d\le\ell$, direct comparison of the two radial profiles
in \eqref{eq:app-radial-lower} bounds the negative part of the
nonlinear integrand by $C(d/\ell)U^{p_c+1}$.
On $B_\ell$ the integral of $U^{p_c+1}$ is at most $C\theta$;
on larger annuli the same bound follows by summation using
$U^{p_c+1}\le C h^{-n}(1+r/\ell)^{-2n}$ and Bishop--Gromov.
On the support of $\nabla\phi$, $U/u\le C$ and
$U\le C h^{-a}(\ell/T)^{n-2}$.
By \eqref{eq:app-grad-int} and
$V_g(B_{4T})\le C\theta T^n$, the term with $\nabla u$ on the
right of \eqref{eq:app-picone} is at most
$C\theta(\ell/T)^a$. The radial term has the smaller bound
$C\theta(\ell/T)^{n-2}$ by differentiating $U$.
So, for $\varepsilon=d/\ell+(\ell/T)^a$,
\begin{equation}\label{eq:app-core-error}
 \int_{B_T} U^2 |u^{p_c-1}-U^{p_c-1}|
    +\int_{B_T}U|U'|\,dD_x\le C\theta\varepsilon .
\end{equation}

We give the fixed-scale consequences as $\varepsilon\to0$.
Write $v_r=V_g(B_r(x))$ and $A_r=r^{1-n}v_r'$.
Testing the radial divergence gives
$r v_r'=n v_r-\int_{B_r}r\,dD_x$ for almost every $r$;
on $(0,\infty)$ one also has
$-dA_r=r^{1-n}(r_\#D_x)$, where $r_\#D_x$ is the pushforward
of the measure by the distance function.
The first identity has the corresponding right limit with
$\overline B_r$ on the right. On every fixed $B_{S\ell}$,
$U|U'|\ge c_S\ell^{-n}r$, so \eqref{eq:app-core-error}
controls $\int_{B_{S\ell}}r\,dD_x$ by $C_S\varepsilon\theta\ell^n$.
The first identity at $\ell$ gives $A_{\ell+}/\theta\to n$.
The second then gives $A_{r+}/\theta\to n$ uniformly on each
fixed interval $s_0\ell\le r\le S\ell$, with $s_0>0$.
Using the first identity again yields, for fixed $\rho>0$,
\[
 \frac{V_g(B_{\rho\ell})}{\theta\ell^n}\longrightarrow \rho^n.
\]
On each fixed $B_{S\ell}$, \eqref{eq:app-radial-lower} bounds
$u/U(0)$ and $U/U(0)$ above and away from zero. The gradient
bound for $\sqrt w$ bounds the Lipschitz norms of both profiles
at scale $\ell$. Thus \eqref{eq:app-core-error} gives uniform
convergence of $(u-U)/U(0)$ to zero at fixed scaled radii:
a discrepancy of size $\eta$ at a point persists on a ball
of radius $c_S\eta\ell$, of volume at least
$c_S\eta^n\theta\ell^n$ by relative Bishop--Gromov, whereas the
normalized $L^1$ discrepancy on $B_{(S+1)\ell}$ is
$O_S(\varepsilon)$. It follows in particular that, for fixed $S>0$,
\begin{equation}\label{eq:app-core-limits}
 \sup_{B_{S\ell}}\left|
 \frac{\sqrt w}{L\ell}-\sqrt{1+(r/\ell)^2}\right|\to0,\qquad
 \int_{B_{S\ell}}u^{p_c}
   = n\theta\int_0^{S\ell}U(r)^{p_c} r^{n-1}\,dr
        +o(\theta L^{2-n}) .
\end{equation}
The last assertion follows by integrating the limiting radial
profile against the convergent rescaled ball volumes.

\subsection{First contact and normalized fluxes}

Suppose that \eqref{eq:sup-inf} fails. Along a sequence of
solutions put $S=\sup_{B_{R_*}(o)}u$, $m=\inf_{B_{2R_*}(o)}u$ and
$\Lambda=R_*^{n-2}Sm\to\infty$. The positive test $\phi^2/u$
in the equation gives
$\int\phi^2 u^{p_c-1}\le\int|\nabla\phi|^2$, with $\phi=1$ on
$B_{2R_*}(o)$ and supported in $B_{3R_*}(o)$. Thus $m\le C R_*^{-a}$.
Choose $y\in\overline B_{R_*}(o)$ realizing $S$ and maximize
$u(z)(R_*/2-d_g(y,z))^{n-2}$ on $\overline B_{R_*/2}(y)$.
The maximum is attained at a point $x$ with
$t=R_*/2-d_g(y,x)>0$, and
\[
 u(x)\ge S,\qquad t^{n-2}u(x)\ge (R_*/2)^{n-2}S.
\]
The point is inside the artificial ball and can lie on $\partial M$.
Selection uses only continuity. Set
\[
\begin{gathered}
 \beta=\frac1{2(n-2)},\qquad \delta_{\rm sel}=\Lambda^{-\beta},\qquad
 R=\delta_{\rm sel} t/4,\\
 \underline{w}=w(x)(1-\delta_{\rm sel})^2,\qquad
 W=\sqrt a\,m^{-1/a},\qquad T_0=(u(x)/m)^{1/(n-2)}.
\end{gathered}
\]
The maximum property gives $\underline{w}\le w\le W$ on $B_{4R}(x)$,
$W/\underline{w}\le C T_0^2$, and
\[
 R/(\underline{w}T_0)\ge c\Lambda^\beta,\qquad T_0\to\infty .
\]
The first bound follows directly from
$t^{n-2}u(x)m\ge 2^{2-n}\Lambda$, and the second from
$S/m\ge c\Lambda$.
Multiplying \eqref{eq:app-higher-f} by $\underline{w}$, both errors tend to
zero, since $\underline{w} W/R^2\le C\Lambda^{-2\beta}$ and
$(\underline{w}/R)^\sigma (W/\underline{w})^\kappa\le C\Lambda^{-\beta\sigma}$.
We can choose $h$ such that $f\le1/h$ on $B_{R/4}(x)$ and
$h/w(x)\to1$. Take $T=R/16$ in the radial comparison.
Then $d/\ell\to0$ and $\ell/T\to0$, and \eqref{eq:app-core-limits}
holds.

Put $K_0=(2na)^a$ and choose $K_1=2K_0$.
For each fixed $S_1\ge1$, the radial comparison shows that
$r^{n-2}u<K_1/u(x)$ on $B_{S_1\ell}(x)$ for all sufficiently
late members of the sequence. Indeed
$\sup_r r^{n-2}U(r)u(x)=K_0(h/w(x))^a\to K_0$,
and the scaled uniform error in \eqref{eq:app-core-limits}
contributes $o(1)$ on that ball. Set $r_1=2(K_1/(m u(x)))^{1/(n-2)}=o(R)$.
A minimizing segment from $x$ to a point at distance greater
than $r_1$ contains a point with $r=r_1$. Such a point exists by
noncompactness and properness. Since $u\ge m$ there,
$r^{n-2}u>K_1/u(x)$ at that point.
By continuity and properness there is a first radius $R_c$
with equality at a point $x_c$. Hence $\ell/R_c\to0$,
$R_c/R\to0$, and, with $s=\sqrt w$,
\begin{equation}\label{eq:app-contact}
 s\ge\lambda Lr\quad (r<R_c),\qquad
 s(x_c)=\lambda L R_c,\qquad
 \lambda=(K_0/K_1)^{1/(n-2)}(h/w(x))^{1/2}.
\end{equation}
In particular $0<\lambda_-\le\lambda\le\lambda_+<1$ for
fixed constants along the sequence. No differential assertion
is made at $x_c$.
Put $z=s(x)/(LR_c)$, so $z\to0$.
All fixed dilations of $B_{R_c}(x)$ are eventually contained
in $B_{R/4}(x)$, where $f\le1/h$.

Let $\xi$ be one on $B_{R_c/2}$ and zero outside $B_{3R_c/4}$.
Consider levels $t< t_{\max}=\lambda_-LR_c/4$ and the localized
sublevels $\Omega_t=\{s<t\}\cap B_{3R_c/4}$.
They lie where $\xi=1$. Define
\[
 F(t)=t^{1-n}\int_{\{s=t\}}\xi|\nabla s|,\qquad
 J(t)=t^{1-n}\int_{\{s=t\}}\xi|\nabla s|^3,\qquad
 F_*=n\theta L^{2-n},\quad J_*=L^2 F_* .
\]
Level integrals are relative to the interior of $M$. The weak
equation and coarea give
$\int_{\Omega_t}u^{p_c}=(n-2)a^{a/2}F(t)$ for almost every $t$,
by testing with a linear approximation of $\xi{\bf1}_{\{s<t\}}$.
The model total mass with radial density
$n\theta r^{n-1}$ is $(n-2)a^{a/2}F_*$, as follows from
$\lim_{r\to\infty}r^{n-1}|U'|=(n-2)a^{a/2}L^{2-n}$.

Here is the energy identity for these levels. From
$\Delta_gs=(n-1)|\nabla s|^2/s+1/(2s^3)$,
$f=2n|\nabla s|^2+s^{-2}$ and $\partial_\eta s=0$,
testing \eqref{eq:hsw-neumann} by $\xi\chi(s)/n$, with
$\chi$ nonnegative, decreasing and vanishing above $t_{\max}$,
gives, for $k=4-2n$,
\begin{align}
 I+B
 &=2\int \xi|\nabla s|^4
     [s^k\chi''(s)+(k+n-1)s^{k-1}\chi'(s)] +\frac{n+2}{n}\int \xi s^{k-3}\chi'(s)|\nabla s|^2 ,
 \label{eq:app-level-energy}
\end{align}
where $I=\int\xi\chi(s)w^{1-n}(|E|^2+\Ric(\nabla w,\nabla w))$
and $B=\int_{\partial M}\xi\chi(s)w^{1-n}
\mathrm{II}^{\partial M}(\nabla w,\nabla w)\,dA_g$.
Indeed, the first test gives
$-n^{-1}\int \xi s^k\chi'(s)\langle\nabla f,\nabla s\rangle$.
Integrate by parts, substitute the formula for $f$, and subtract
the integral of $\operatorname{div}(s^{k-2}\chi'(s)\nabla s)$
with coefficient $1/n$. It vanishes by tangency and localization.
The coefficient of the remaining linear term is
$[(k+2n-1)-(k+n-3)]/n=(n+2)/n$.
The critical set of $s$ has zero volume, since the Hessian of
$w$ vanishes almost everywhere on $\{\nabla w=0\}$ whereas
$\Delta_gw>0$. Thus coarea and distributional integration in
$t$ give
\begin{equation}\label{eq:app-dj}
 dJ\ge \frac{n+2}{2n}t^{-3}F\,dt,\qquad
 I\le 2\int(-t^{k+n-1}\chi'(t))\,dJ(t).
\end{equation}
Both statements use $B\ge0$. In particular $J$ has a
nondecreasing representative and $J\le L^2F$.

We claim that for every fixed interval
$[c_1LR_c,c_2LR_c]\subset(0,t_{\max})$ with
$0<c_1<c_2<\lambda_-/4$,
\begin{equation}\label{eq:app-flux-limit}
 \operatorname*{ess\,sup}_{c_1LR_c<t<c_2LR_c}
 \bigl(|F(t)/F_*-1|+|J(t)/J_*-1|\bigr)\to0 .
\end{equation}
For $F$, first fix a large $S_1$. Every such sublevel contains
$B_{S_1\ell}$ eventually, using $s\le s(x)+Lr$. The mass of
$\Omega_t$ outside that ball is at most $CF_*S_1^{-2}$,
by \eqref{eq:app-contact} and dyadic volume comparison:
$u^{p_c}\le C(Lr)^{-(n+2)}$ there. The core mass converges by
\eqref{eq:app-core-limits}. Letting $S_1$ grow proves the
claim about $F$.

For the lower bound on $J$, fix large $S_1$ and consider the
two core levels $t_i=S_i L\ell$, where $S_2=2S_1$.
The uniform profile comparison squeezes the sublevel at $t_i$
between balls whose radii divided by $\ell$ tend to
$\sqrt{S_i^2-1}$. The radial lower bound in \eqref{eq:app-contact}
ensures that these sublevels lie in a fixed multiple of $B_\ell$,
where this comparison applies. Hence, the volume of
the shell between the two levels, divided by
$\theta L^{-n}(t_2^n-t_1^n)$, has limit $1+O(S_1^{-2})$.
Every intermediate level contains $B_{c S_1\ell}$ for a
fixed $c>0$, so the mass comparison gives
$F(t)\ge (1-O(S_1^{-2})-o(1))F_*$ on this interval.
Coarea and Cauchy--Schwarz on the shell $\mathcal S$ give
\[
 \left(\int_{t_1}^{t_2} t^{n-1}F(t)\,dt\right)^2
 \le V_g(\mathcal S)\int_{t_1}^{t_2}t^{n-1}J(t)\,dt .
\]
It follows that the increasing representative of $J$ at $t_2$ is
at least $(1-O(S_1^{-2})-o(1))J_*$.
Since $t_2/(LR_c)\to0$, this lower bound persists up to the
interval in \eqref{eq:app-flux-limit}. The upper bound follows
from $J\le L^2 F$. Now let $S_1$ grow.

\subsection{Excluding contact by weak Harnack chains}

We finish the contradiction in intrinsic balls, using the
specific simplified contact inequality at $p=2$.
Let $Q=B_{\alpha R_c}(x)$, where $\alpha>0$ is fixed small
enough that the fixed Poincar\'e dilation of $Q$ lies in a
sublevel $s<cLR_c$ with $c<\lambda_-/4$. This is possible since
$s\le s(x)+Lr$. Choose a level cutoff in
\eqref{eq:app-dj} that equals one on that sublevel
and whose derivative is supported in a fixed interval
as in \eqref{eq:app-flux-limit}, with
$|\chi'|\le C/(LR_c)$. The difference of $J$ at the two
endpoints is $o(J_*)$, and hence
\[
 \int_{\text{dilation of }Q}w^{1-n}|E|^2
       =o\bigl(J_*(LR_c)^{2-n}\bigr).
\]
Put $\mu=hf$ and $\mathsf{a}=|\nabla s|^2/L^2$.
The formulas for $f$ and $\nabla f$ give
\[
 \mu=\mathsf{a}+\frac h w,\quad 0<\mu\le1,\qquad
 |\nabla\mu|^2\le C h^2L^2 w^{n-2}
                              \,w^{1-n}|E|^2 .
\]
Since $w\le C(LR_c)^2$ on the dilated ball and
$hL^2=1/(2n)$, we obtain
$\int_{\text{dilation of }Q}|\nabla\mu|^2
=o(\theta R_c^{n-2})$.

Choose two fixed levels $\zeta_1 LR_c<\zeta_2 LR_c$ with
$0<\zeta_1<\zeta_2<\lambda_-\alpha/2$.
Their intervening region $\mathcal U$ lies in $Q$ by
\eqref{eq:app-contact}. Coarea and
\eqref{eq:app-flux-limit} give
\[
\begin{aligned}
 \int_{\mathcal U}\mathsf{a}
 &=L^{-2}\int_{\zeta_1LR_c}^{\zeta_2LR_c}t^{n-1}F(t)\,dt
 \ge c\theta R_c^n,\\
 \int_{\mathcal U}\mathsf{a}(1-\mathsf{a})
 &=L^{-4}\int_{\zeta_1LR_c}^{\zeta_2LR_c}
        t^{n-1}(L^2F(t)-J(t))\,dt=o(\theta R_c^n).
\end{aligned}
\]
Since $\mathsf{a}\le1$ and $V_g(B_{R_c})\le\theta R_c^n$,
the volumes of $\mathcal U$, $Q$, and $B_{R_c}$ are comparable
to $\theta R_c^n$. In particular, the mean $\mu_Q$ stays
bounded away from zero. Poincar\'e gives
$V_g(Q)^{-1}\int_Q|\mu-\mu_Q|^2=o(1)$. On $\mathcal U$,
$h/w\le C(\ell/R_c)^2\to0$, and
$\mu(1-\mu)\le \mathsf{a}(1-\mathsf{a})+h/w$. Since $\mathcal U$ occupies a
fixed positive fraction of $Q$ and $s(1-s)$ is Lipschitz
on $[0,1]$, these estimates yield
$\mu_Q(1-\mu_Q)\to0$. Thus $V_g(Q)^{-1}\int_Q(1-\mu)\to0$.

We propagate this convergence along intrinsic balls. On an
annulus $\varepsilon R_c<r<(1-\varepsilon)R_c$ with a fixed
$\varepsilon>0$, the function $1-\max\{\mu,1/4\}$ is a
nonnegative weak supersolution. To check this, use
\eqref{eq:hsw-neumann} on $\{\mu>1/4\}$ and approximate the
positive-part truncation there by increasing smooth
truncations. The boundary part of the measure is favorable.
The scalar coefficient can be divided by $(LR_c)^{4-2n}$ and
set to one outside the active set. It is then uniformly
elliptic, since $\lambda_-Lr\le s\le L(r+zR_c)$.
The truncated function is between $(1-\mu)/2$ and
$1-\mu$. For a target outside $B_{\alpha R_c/2}$, start on a minimizing
segment from $x$ to the target at radius $\alpha R_c/2$, where
a ball of sufficiently small fixed fractional radius lies in $Q$.
Apply homogeneous
\eqref{eq:app-weak-harnack} on a finite chain of balls of fixed
fractional radius along that segment, with center spacing less than
half the ball radius. If the normalized
$L^\nu$ mean on one ball tends to zero, the essential
infimum on the next inner ball tends to zero by overlap and
relative volume comparison. The next normalized $L^\nu$
mean therefore tends to zero. All constants are uniform for
fixed $\varepsilon,\alpha$ and fixed chain radii.
The estimate on $Q$ already controls the portion closer to $x$.
A covering by balls of this radius has bounded multiplicity
and cardinality by doubling. It follows, for each fixed
$\eta>0$ and on each annulus separated from the center,
that $1-\mu$ tends to zero in every finite normalized
$L^s$ norm up to radius $(1-\eta)R_c$.
On $B_{\varepsilon R_c}(x)$ the ratio of the volume to
$\theta R_c^n$ is at most $\varepsilon^n$ eventually,
by $\ell/R_c\to0$ and Bishop--Gromov.
Letting $\varepsilon\downarrow0$ therefore gives
\[
 \left(\frac{1}{V_g(B_{R_c})}
 \int_{B_{(1-\eta)R_c}}(1-\mu)^s\right)^{1/s}\to0
 \qquad(1\le s<\infty).
\]

Finally put
\[
 \mathcal V=\frac{r^2}{2}-\frac{w}{2L^2}
                    +R_c^2\left(z+\frac{z^2}{2}\right).
\]
Since $s\le L(r+zR_c)$, we have $\mathcal V\ge0$ on $B_{R_c}$,
$\mathcal V(x)=zR_c^2$, and $|\nabla\mathcal V|\le3R_c$
there for all sufficiently late members of the sequence.
In the sense of measures,
$\boldsymbol\Delta_N\mathcal V\le n(1-\mu)dV_g$ by
\eqref{eq:lap-comp-square} and $1/(2L^2)=nh$.
Fix $\eta>0$ small compared to $1-\lambda_+^2$.
Let $x'$ lie at distance $(1-\eta)R_c$ on a minimizing
segment from $x$ to $x_c$. Use
\eqref{eq:app-weak-harnack} for $\mathcal V/R_c^2$ on a
chain along that segment, with ball radii a sufficiently
small fixed multiple of $\eta R_c$.
The scaled source norms tend to zero, by the preceding
estimates with $\eta/2$ and relative volume comparison.
At the first ball the infimum is bounded by $z$.
The overlapping chain shows that the final normalized
$L^\nu$ mean tends to zero. Since $\mathcal V/R_c^2$ has
Lipschitz constant at most $3/R_c$, relative volume
comparison then gives $\mathcal V(x')/R_c^2\to0$.
On the other hand \eqref{eq:app-contact} gives
$\mathcal V(x_c)/R_c^2\ge(1-\lambda_+^2)/2$.
The Lipschitz bound and $d_g(x',x_c)=\eta R_c$ contradict
the choice of $\eta$. This proves \eqref{eq:sup-inf}.

\section*{Funding}
The first author was partially supported by the Brazilian National Council for Scientific and Technological Development, Brazil [Grants: 402563/2023-9 and 304381/2026-8 to M.B.], and both were partially supported by Coordination for the Improvement of Higher Education Personnel [Finance code - 001].

\section*{Data Availability}
Data availability is not applicable to this article, as no data sets were generated or analyzed in the course of this research.

\section*{Conflict of Interest}
The authors declare that they have no conflict of interest related to this article.

\section*{AI disclosure}

A generative AI tool (ChatGPT-6.2) was used to assist with english language, organization of the exposition, and discussion and checking of selected calculations. The authors take full responsibility for the mathematical statements, proofs, and references.

\end{document}